\documentclass[11pt]{article}
\usepackage{amsmath,amssymb,amsthm,mathtools,titlesec}
\usepackage[margin=1in]{geometry}
\usepackage{enumitem}
\usepackage[dvipsnames]{xcolor}
\usepackage{microtype}
\usepackage[colorlinks=true,linkcolor=MidnightBlue,citecolor=MidnightBlue,urlcolor=MidnightBlue]{hyperref}
\usepackage[capitalize,nameinlink]{cleveref}
\usepackage{times}

\titleformat{\section}[runin]{\normalfont\bfseries}{\thesection.}{0.5em}{}[.]
\titlespacing*{\section}{0pt}{2.5ex plus 1ex minus .2ex}{0.5em}
\titleformat{\subsection}[runin]{\normalfont\bfseries}{\thesubsection.}{0.5em}{}[.]
\titlespacing*{\subsection}{0pt}{1.5ex plus .5ex minus .2ex}{0.5em}
\newtheorem{theorem}{Theorem}[section]

\newtheorem{lemma}[theorem]{Lemma}

\newtheorem*{mainthm}{Main Theorem}
\newcommand{\Gr}{\mathrm{Gr}}
\newcommand{\mainthmref}{\hyperref[mthm:main]{Main Theorem}}
\theoremstyle{definition}

\newtheorem{conjecture}[theorem]{Conjecture}
\newtheorem{question}[theorem]{Question}

\title{Fusion categories of prime global dimension}
\author{Yue Meng, Andrew Schopieray, Zhiqiang Yu}
\date{}

\begin{document}

\maketitle

\begin{abstract}
We prove that with one exception, up to equivalence, a fusion category over the complex numbers whose global dimension is a prime integer $p$ is pointed.
\end{abstract}

\section{Introduction}\label{sec:intro}
A fusion category $\mathcal{C}$ over $\mathbb{C}$ in the sense of \cite{MR2183279} has two notions of dimension. The Frobenius--Perron dimension $\mathrm{FPdim}(\mathcal{C})$ \cite[Section 8.2]{MR2183279} needs only the combinatorial data of the fusion ring, while the global dimension \cite[Definition 2.2]{MR2183279} requires categorical data. If $\mathrm{FPdim}(\mathcal{C})$ is a prime $p$, then $\mathcal{C}$ is pointed: it is equivalent to the category $\mathrm{Vec}_{\mathbb{Z}/p\mathbb{Z}}^\omega$ of $\mathbb{Z}/p\mathbb{Z}$-graded vector spaces with associativity given by some $\omega\in H^3(\mathbb{Z}/p\mathbb{Z},\mathbb{C}^\times)$ \cite[Corollary~8.30]{MR2183279}. When $\dim(\mathcal{C})$ is prime instead, the only known non-pointed example is $\mathrm{Fib}\boxtimes\mathrm{Fib}^\sigma$, the Deligne tensor product of the rank $2$ Fibonacci category $\mathrm{Fib}$ with its Galois conjugate, whose global dimension is $5$ \cite[Example~2.4]{MR4167661}. There are no others.

\phantomsection\label{mthm:main}
\begin{mainthm}[\cref{sec:gauss}]
Let $\mathcal{C}$ be a fusion category over $\mathbb{C}$ whose global dimension is a prime $p\in\mathbb{Z}$. Then $\mathcal{C}$ is pointed, or $\mathcal{C}\simeq\mathrm{Fib}\boxtimes\mathrm{Fib}^\sigma$.
\end{mainthm}
This culminates earlier work of the three authors. Inspired by \cite[Question 4.3]{Yu22} of the third author, the second author showed that if $\mathcal{C}$ is spherical and $\dim(\mathcal{C})=p$ is prime, each formal codegree of $\mathcal{C}$ has the form $pu$ with $u$ a totally positive unit of $\mathbb{Q}(\zeta_p)^+$ \cite[Lemma~5.1, Corollary~5.3]{MR4167661}. Siegel's trace theorem \cite[Theorem III]{MR12092} gives the partial result that $\mathcal{C}$ is pointed when $(p-1)/2$ is prime and $p\ne5$ \cite[Theorem~5.5]{MR4167661}. It was subsequently shown by the third author that $\mathbb{Q}(\mathrm{FPdim}(\mathcal{C}))$ is a proper subfield of $\mathbb{Q}(\zeta_p)^+$ of degree at least $3$ when $\mathcal{C}$ is not pointed and $p>5$ \cite[Proposition~3.6]{MR4564492}. Moreover, non-simple modular fusion categories of global dimension $p^2$ were completely classified \cite[Theorem 4.14]{MR4564492}, which gave further evidence that spherical fusion categories of prime global dimension $p$ are pointed if $p\neq 5$. Most recently, the first and third authors treated primes $p=4q+1$ with $q$ prime \cite{MengYu}; a sharp lower bound was proven for traces of the totally positive units $u$ under various assumptions, which led to the present work.

Our proof does not use a pivotal structure on $\mathcal{C}$; it has recently been shown that fusion categories without pivotal structures exist \cite{hanlin2026fusioncategoriespivotalstructures}. The tools of modular fusion categories can be leveraged by constructing a sphericalization $\mathcal{D}$ of $\mathcal{C}$ and then studying its Drinfeld center (\cref{sec:spherical}). We first remove the assumption of sphericality from \cite[Corollary 5.3]{MR4167661} of the second author using Galois and parity arguments.  This places the dimensions of $\mathcal{D}$ in $\mathbb{Q}(\zeta_p)^+$ and bounds the rank (\cref{sec:rank}). The equivariantization of the sphericalization construction provides $z\in\mathcal{B}$ with $\dim(z)=\theta_z=-1$, and we show that the simple objects $Y$ with $S_{z,Y}=\dim_{\mathcal{B}}(Y)$ have twists of $p$-power order effectively removing the prime $2$ issues caused by the sphericalization. Higher Gauss sums \cite{MR3997136} and Ostrik's results on formal codegrees \cite{MR3427429} bound the spread of the Galois conjugates of $p/\mathrm{FPdim}(\mathcal{C})$ from above, Gauss periods bound it from below, forcing $p=5$. There $\mathcal{C}$ is shown to be spherical, so Ostrik's classification \cite[Example~5.1.2]{MR3943751} applies (\cref{sec:gauss}).

\subsection*{Acknowledgments}
Z. Yu is supported
by NSFC Grant No. 12571041 and Qinglan Project of Yangzhou University. The authors acknowledge the use of Claude (Anthropic) and ChatGPT (OpenAI) in the preparation of this manuscript, including the literature search, suggestions for intermediate claims and proof steps, and the drafting of text. All mathematical statements, proofs and references were independently checked by the authors, who take sole responsibility for the contents of the paper.

\section{The sphericalization and the induced objects}\label{sec:spherical}
Throughout, $\mathcal{C}$ is a fusion category over $\mathbb{C}$ with tensor unit $\mathbf 1$.  We denote the set of isomorphism classes of simple objects by $\mathcal{O}(\mathcal{C})$ with $r:=|\mathcal{O}(\mathcal{C})|$. We denote the global dimension $\dim(\mathcal{C})$ and the Frobenius-Perron dimension $\mathrm{FPdim}(\mathcal{C})$. For combinatorial arguments, $\Gr(\mathcal{C})$ will denote the Grothendieck ring of $\mathcal{C}$. 

Each $X\in\mathcal{O}(\mathcal{C})$ has $X\cong X^{**}$ \cite[Proposition~2.1]{MR2183279}. Let $\mathcal{D}$ be the \emph{sphericalization} of $\mathcal{C}$, called the pivotalization in \cite[Definition~7.21.9]{MR3242743}, which is a spherical fusion category \cite[Corollary~7.21.10]{MR3242743}. It is the $\mathbb{Z}/2\mathbb{Z}$-equivariantization of $\mathcal{C}$ for the double-dual action: its simple objects are pairs $(X,f)$ with $X\in\mathcal{O}(\mathcal{C})$ and $f\colon X\to X^{**}$ a suitably normalized isomorphism, and its pivotal structure is $f$ on $(X,f)$. Let $\pi\colon\mathcal{D}\to\mathcal{C}$ be the forgetful functor $(X,f)\mapsto X$. Each $X\in\mathcal{O}(\mathcal{C})$ has two simple lifts $X^\pm=(X,\pm f)$, labeled arbitrarily, and the nontrivial lift $\delta=(\mathbf 1,-\mathrm{id})$ of $\mathbf 1$ interchanges them under tensor product \cite[Section~5.1]{MR3427429}. Writing $q_X=\dim_{\mathcal{D}}(X^+)$, we have $\dim_{\mathcal{D}}(X^-)=-q_X$, $q_X^2=|X|^2$, $\sum_X q_X^2=p$, $\dim(\mathcal{D})=2p$, and $\mathrm{FPdim}(\mathcal{D})=2\mathrm{FPdim}(\mathcal{C})$. The last two equalities are \cite[Remark~7.21.11]{MR3242743}, and $q_X^2=|X|^2$ because $\mathcal{D}$ is spherical \cite[Corollary~2.10]{MR2183279} and $\pi$ preserves squared norms \cite[proof of Theorem~7.21.12]{MR3242743}. In particular each $q_X$ is a nonzero real algebraic integer, as $|X|^2>0$ \cite[Theorem~2.3]{MR2183279}.

Set $\mathcal{B}:=\mathcal{Z}(\mathcal{D})$ with the spherical structure inherited from $\mathcal{D}$ \cite[Proposition~3.9]{MR1966525}; it is a modular fusion category \cite[Theorem~1.2]{MR1966525}. Let $F\colon\mathcal{B}\to\mathcal{D}$ be the forgetful functor and $I$ its right adjoint. Write $S$ for the unnormalized modular matrix of $\mathcal{B}$, $T$ for its twist matrix, $D_Y=\dim_{\mathcal{B}}(Y)$ and $\theta_Y=T_{Y,Y}$. Thus $S_{\mathbf 1,Y}=D_Y$ and $\dim(\mathcal{B})=4p^2$. For each simple $Y$, the map $\psi_Y([U])=S_{U,Y}/D_Y$ is a character of $\Gr(\mathcal{B})$. The entries of $S$ are algebraic integers because both $D_Y$ and the eigenvalue $\psi_Y([U])$ are algebraic integers.

The canonical braided embedding $\mathrm{Rep}(\mathbb{Z}/2\mathbb{Z})\to\mathcal{Z}(\mathcal{D})$ attached to the equivariantization \cite[Proposition~8.23.1]{MR3242743} sends the sign representation to an object $z$ with $F(z)=\delta$.
The braiding on this copy of $\mathrm{Rep}(\mathbb{Z}/2\mathbb{Z})$ is the usual symmetry, so $c_{z,z}=\mathrm{id}_{z\otimes z}$, and $D_z=\dim_{\mathcal{D}}(\delta)=-1$. Taking the partial trace of $c_{z,z}$ gives $\theta_z=D_z$, so that
\begin{equation}\label{eq:sign}
z^2=\mathbf 1,\qquad D_z=-1,\qquad\text{and}\qquad \theta_z=-1.
\end{equation}

For an irreducible complex representation $E$ of $\Gr(\mathcal{C})$, write $f_E$ for its formal codegree \cite{MR2576705} and inflate $E$ to $\Gr(\mathcal{D})$ along $\pi$. The map on Grothendieck rings is surjective and identifies the two lifts of each simple object, so the inflated representation is irreducible. Its formal codegree is $2f_E$, because the defining central element $\sum_{U\in\mathcal{O}(\mathcal{D})}\mathrm{Tr}_E([U])[U^*]$ maps to twice its counterpart for $\mathcal{C}$ under $\pi$. Ostrik's induction theorem \cite[Theorems~2.5 and~2.13]{MR3427429}, applied to $\mathcal{D}$, gives distinct simple objects $A_E\subset I(\mathbf 1)$ satisfying
\begin{equation}\label{eq:induced}
\theta_{A_E}=1,\qquad [I(\mathbf 1):A_E]=\dim_{\mathbb{C}}E,\qquad D_{A_E}=\frac{p}{f_E}>0,\qquad\text{and}\qquad \psi_{A_E}([z])=1.
\end{equation}
For the last identity, $\psi_{A_E}([U])$ is the scalar by which $[F(U)]$ acts on the inflated representation $E$, by the construction of $A_E$ in \cite[Section~2.3]{MR3427429}, and $\pi F(z)=\mathbf 1$. The positivity in \eqref{eq:induced} follows from positivity of the formal codegrees of $\mathcal{D}$ \cite[Remark~2.12]{MR3427429}.

Let $W:=A_{\mathrm{FPdim}}$ correspond to the Frobenius--Perron character of $\mathcal{C}$. Tensor functors preserve Frobenius--Perron dimensions, so on $\Gr(\mathcal{B})$ the character $\psi_W$ is $\mathrm{FPdim}$. In particular, we have $\theta_W=1$, $D_W=\varepsilon:=p/\mathrm{FPdim}(\mathcal{C})$, $\psi_W([z])=1$, and importantly for all $Y\in\mathcal{O}(\mathcal{B})$,
\begin{equation}\label{eq:W}
S_{W,Y}=D_W\,\mathrm{FPdim}(Y)\ne0.
\end{equation}
More generally, for $\sigma\in\mathrm{Gal}(\overline{\mathbb{Q}}/\mathbb{Q})$ the character $\sigma(\mathrm{FPdim})$ of $\Gr(\mathcal{C})$ has formal codegree $\sigma(\mathrm{FPdim}(\mathcal{C}))$; let $W_\sigma$ be its object $A_E$, so that $D_{W_\sigma}=\sigma(\varepsilon)$. Hence the algebraic integer $\varepsilon$ is totally positive by \eqref{eq:induced}, and $\varepsilon\le1$ by \cite[Proposition~8.22]{MR2183279}. The equality $\dim_{\mathcal{B}}(W)=\dim_{\mathcal{D}}(F(W))$ shows that $K:=\mathbb{Q}(\varepsilon)=\mathbb{Q}(\mathrm{FPdim}(\mathcal{C}))$ is contained in $L:=\mathbb{Q}(q_X:X\in\mathcal{O}(\mathcal{C}))$. A rational $\varepsilon$ would equal one, and $\mathrm{FPdim}(\mathcal{C})=p$ would imply pointedness by \cite[Corollary~8.30]{MR2183279}. Thus $\varepsilon$ is irrational whenever $\mathcal{C}$ is not pointed.

\section{The dimension field and the rank}\label{sec:rank}
Assume henceforth that $\mathcal{C}$ is not pointed. Set $N:=\mathrm{ord}(T)$, which equals $\mathrm{FSexp}(\mathcal{D})$ \cite[Section~5]{MR2725181}. As $\dim(\mathcal{D})=2p$, the Cauchy theorem \cite[Theorem~3.9]{MR3486174} implies that $N$ and $2p$ have
the same prime divisors. The canonical modular representation of $\mathcal{B}$ has matrices $s=S/(2p)$ and $T$ for the standard generators $\mathfrak{s},\mathfrak{t}$ of $\operatorname{SL}_2(\mathbb{Z})$; no rescaling of $T$ is needed because the central charge is trivial. This representation factors through $\operatorname{SL}_2(\mathbb{Z}/N\mathbb{Z})$ and has entries in $\mathbb{Q}(\zeta_N)$ \cite[Theorem~6.7 and Proposition~5.7]{MR2725181}. The identity $\dim_{\mathcal{B}}(I(U))=2p\dim_{\mathcal{D}}(U)$, obtained from $FI(U)\cong\bigoplus_{V} V\otimes U\otimes V^*$ \cite[Proposition~5.4]{MR2183279}, gives $L\subseteq\mathbb{Q}(\zeta_N)\cap\mathbb{R}=\mathbb{Q}(\zeta_N)^+$. So $L$ is a totally real abelian field, and $k:=[L:\mathbb{Q}]\ge2$ because $\varepsilon\in L$ is irrational.

The characters $\chi_\sigma:=\sigma(\dim_{\mathcal{D}})$ of $\Gr(\mathcal{D})$, for $\sigma\in\mathrm{Gal}(L/\mathbb{Q})$, are pairwise distinct and satisfy $\chi_\sigma([U^*])=\chi_\sigma([U])$. By \cite[Lemma~2.3]{MR2576705}, the central element $\sum_{U\in\mathcal{O}(\mathcal{D})}\chi_\sigma([U])[U^*]$ acts by zero on every irreducible representation other than $\chi_\sigma$, and on $\chi_\sigma$ by $\sum_U\chi_\sigma([U])^2=\sigma(\dim(\mathcal{D}))=2p$. Applying $\chi_\tau$ and grouping the equal terms of $X^+$ and $X^-$, we find that the $k\times r$ matrix $A_{\sigma,X}=\sigma(q_X)$ satisfies
\begin{equation}\label{eq:orth}
AA^t=p\,\mathrm{Id}_k.
\end{equation}
In particular $k\le r$. For each $X$, the product of the $k$ positive numbers $\sigma(q_X^2)$ is a positive integer, so their mean is at least one. As $\sum_X\sigma(q_X^2)=p$ for each $\sigma$, summing these means over $X$ gives $r\le p$. Equality would force all $\sigma(q_X^2)=1$, so $q_X=\pm1$, contradicting $k\ge2$. Thus $2\le k\le r<p$, so $p$ is odd, and consequently $N=2^ap^b$ for some $a,b\geq1$.

Fix a prime ideal $\mathfrak{P}$ above $2$ in $\mathbb{Z}[\zeta_N]$. As $\mathbb{Z}[\zeta_N]=\mathbb{Z}[\zeta_{2^a},\zeta_{p^b}]$ and every $2^a$-th root of unity is congruent to $1$ modulo $\mathfrak{P}$ \cite[Proposition 6.2 (c)]{milneANT}, each $\gamma\in\mathrm{Gal}(\mathbb{Q}(\zeta_N)/\mathbb{Q}(\zeta_{p^b}))$ fixes $\mathbb{Z}[\zeta_N]$ modulo $\mathfrak{P}$. Thus
\[
\sum_Xq_X\,\gamma(q_X)\equiv\sum_Xq_X^2=p\pmod{\mathfrak{P}}.
\]
If $\gamma|_L$ were nontrivial, \eqref{eq:orth} would make this sum zero, contradicting the oddness of $p$. Therefore $L\subseteq\mathbb{Q}(\zeta_{p^b})^+$. The Galois group of $\mathbb{Q}(\zeta_{p^b})$ is cyclic of order $p^{b-1}(p-1)$, and $p\nmid k$ because $k<p$. So the subgroup fixing $L$ has order divisible by $p^{b-1}$ and contains $\mathrm{Gal}(\mathbb{Q}(\zeta_{p^b})/\mathbb{Q}(\zeta_p))$, that is, $L\subseteq\mathbb{Q}(\zeta_p)$. We have proved
\begin{equation}\label{eq:field}
K\subseteq L\subseteq\mathbb{Q}(\zeta_p)^+,\qquad 2\le k\le(p-1)/2,\qquad p\ge5.
\end{equation}

For a subfield $E\subseteq\mathbb Q(\zeta_p)^+$ of degree
$h\geq 2$, put $\ell:=[\mathbb Q(\zeta_p):E]=(p-1)/h$. Denote by $\mathcal{O}_E$ the ring of all algebraic integers in $E$, which is a free $\mathbb{Z}$-module of rank $h$.
For $x\in E$, write
\[
V_E(x):=\sum_{\sigma:E\hookrightarrow\mathbb R}
\left(\sigma(x)-\frac{\mathrm{Tr}_{E/\mathbb Q}(x)}{h}\right)^2.
\]
\begin{lemma}\label{V_bound}
The Gaussian periods $\eta_1,\dots,\eta_h$, defined as sums of $\zeta_p^u$ over the cosets of the subgroup $H$ of order $\ell$ in $\mathbb F_p^\times$ form an integral basis of $\mathcal{O}_E$, and for $x=\sum_ic_i\eta_i\in\mathcal{O}_E$,
\begin{equation}\label{eq:variance}
V_E(x)=\frac ph\sum_{i<j}(c_i-c_j)^2.
\end{equation}
In particular $V_E(x)\ge p(h-1)/h$ if $x$ is irrational.
\end{lemma}
\begin{proof}
The periods form an integral basis since $H$ permutes the integral basis $\zeta_p,\dots,\zeta_p^{p-1}$ of $\mathbb{Z}[\zeta_p]$ and its invariant lattice is $\mathcal{O}_E$. Let $\bar{c}$ be the mean of the $c_i$. Since the $\eta_i$ are conjugate with sum $-1$, $x-\mathrm{Tr}_{E/\mathbb{Q}}(x)/h=\sum_i(c_i-\bar{c})\eta_i=\sum_{u\in\mathbb{F}_p^\times}a_u\zeta_p^u$ with $\sum_ua_u=0$ and $\sum_ua_u^2=\ell\sum_i(c_i-\bar{c})^2$. Parseval's identity gives $\sum_{t\in\mathbb{F}_p^\times}(\sum_ua_u\zeta_p^{tu})^2=p\sum_ua_u^2$, and each embedding of $E$ occurs $\ell$ times there, so $V_E(x)=p\sum_i(c_i-\bar{c})^2$, which equals the right side of \eqref{eq:variance}. If $x$ is irrational, the integers $c_i$ are not all equal. If $m$ of them are maximal, at least $m(h-m)\ge h-1$ pairs differ by at least one.
\end{proof}

We apply this with $E=L$, so that $h=k$ and $\ell=(p-1)/k$. For $\mathbf e=(1,\ldots,1)^t\in\mathbb R^k$, the $X$-coordinate of $A^t\mathbf e$ is $\mathrm{Tr}_{L/\mathbb Q}(q_X)$, so \eqref{eq:orth} gives
\begin{align*}
\sum_X\bigl(\mathrm{Tr}_{L/\mathbb Q}(q_X)\bigr)^2&=\mathbf e^tAA^t\mathbf e=kp,\\
\sum_X V_L(q_X)&=\mathrm{Tr}_{L/\mathbb Q}\Bigl(\sum_X q_X^2\Bigr)-\frac1k\sum_X\bigl(\mathrm{Tr}_{L/\mathbb Q}(q_X)\bigr)^2=p(k-1).
\end{align*}
If $q_X$ is rational, then it is a nonzero integer, so
$
\bigl(\mathrm{Tr}_{L/\mathbb Q}(q_X)\bigr)^2
=k^2q_X^2\geq k^2.
$
If $q_X$ is irrational, then \cref{V_bound} gives
$V_L(q_X)\geq p(k-1)/k$.
Consequently, there are at most
$\lfloor kp/k^2\rfloor=\ell$ rational $q_X$
and at most $k$ irrational ones.
Since $(k-2)(\ell-2)\geq0$ and $k\ell=p-1$,
we obtain
\begin{equation}\label{eq:rank}
r\leq k+\ell\leq\frac{p+3}{2}.
\end{equation}
\section{Removing the \texorpdfstring{$2$}{2}-part of the twists}\label{sec:twopart}
For $Y\in\mathcal{O}(\mathcal{B})$ put $\lambda_Y=S_{z,Y}/D_Y=\psi_Y([z])$, which is $\pm1$ because $z^2=\mathbf 1$, and let $J=\{Y:\lambda_Y=1\}$. Tensoring with $z$ fixes no simple object, because $D_{zY}=-D_Y\ne0$. The square of the braiding between $z$ and $Y$ acts on the simple object $zY$ by the scalar $S_{z,Y}/(D_zD_Y)=-\lambda_Y$. The balancing identity and \eqref{eq:sign} give
\begin{equation}\label{eq:zY}
\theta_{zY}=\lambda_Y\theta_Y,\qquad\lambda_{zY}=\lambda_Y,\qquad S_{zY,Z}=\lambda_ZS_{Y,Z}.
\end{equation}
The middle identity follows from the first by applying it twice, and the last from multiplicativity of $\psi_Z$. In particular $J$ is a union of orbits of $Y\mapsto zY$, each with exactly one member of positive dimension. Let $\mathcal{R}$ be the set of these members; by \eqref{eq:induced} it contains every $A_E$, among them every $W_\sigma$.

Let $R=\mathbb{Z}[\zeta_N]$.
The localization
$\Lambda := R_{\mathfrak{P}} = \{\frac{\alpha}{\beta} \bigm| \alpha \in R,\ \beta \in R \setminus \mathfrak{P}\}$
is a local ring with maximal ideal $\mathfrak{P}\Lambda$
and residue field $\Lambda/\mathfrak{P}\Lambda\cong R/\mathfrak{P}$
of characteristic $2$.  
A representation is integral at $\mathfrak{P}$ if its matrices have entries in $\Lambda$ for some basis.  For simplicity, we write modulo $\mathfrak{P}$
for modulo $\mathfrak{P}\Lambda$. In particular, every odd integer
is a unit in $\Lambda$, and a matrix over $\Lambda$ is invertible
if and only if its reduction modulo $\mathfrak{P}$ is invertible.

\begin{lemma}\label{lem:twopart}
For every $Y\in J$, the order of $\theta_Y$ divides $p^b$.
\end{lemma}

\begin{proof}
The idea is that, since $p$ is odd, the modular representation restricted to a suitable invariant subspace $\mathcal{V}$ is integral at $\mathfrak{P}$. Modulo $\mathfrak{P}$ the $2$-part of $T$ becomes trivial, and the relations of $\operatorname{SL}_2(\mathbb{Z})$ then force this $2$-part to commute with $s$.

In the canonical modular representation, consider the vectors $w_Y=\mathbf e_Y+\mathbf e_{zY}$ for $Y\in\mathcal{R}$, where $\mathbf e_Y$ is the standard basis vector. Their span $\mathcal{V}$ is invariant: by \eqref{eq:zY}, the coefficients of $s\,w_Y$ vanish outside $J$ and are constant on $z$-orbits in $J$, so
\begin{equation}\label{eq:sV}
T\,w_Y=\theta_Y\,w_Y,\qquad s\,w_Y=\sum_{Z\in\mathcal{R}}\frac{S_{Z,Y}}{p}\,w_Z.
\end{equation}

Let $\rho$ denote the representation on $\mathcal{V}$, and $\Lambda$ the localization of $\mathbb{Z}[\zeta_N]$ at $\mathfrak{P}$. As $p$ is odd, \eqref{eq:sV} shows that in the basis $\{w_Y:Y\in\mathcal{R}\}$ the matrices $\rho(\mathfrak{s})$ and $\rho(\mathfrak{t})$, and their inverses $\rho(\mathfrak{s})^3$ and $\rho(\mathfrak{t})^{N-1}$, have entries in $\Lambda$; hence so does $\rho(g)$ for every $g\in\operatorname{SL}_2(\mathbb{Z})$. By the congruence property, $\rho$ factors through $\operatorname{SL}_2(\mathbb{Z}/N\mathbb{Z})$, which the Chinese remainder theorem identifies with $G_2\times G_p$, where $G_2=\operatorname{SL}_2(\mathbb{Z}/2^a\mathbb{Z})$ and $G_p=\operatorname{SL}_2(\mathbb{Z}/p^b\mathbb{Z})$. Accordingly $\mathfrak{s}=\mathfrak{s}_2\mathfrak{s}_p$ and $\mathfrak{t}=\mathfrak{t}_2\mathfrak{t}_p$, where $\mathfrak{s}_2,\mathfrak{t}_2\in G_2$ commute with $\mathfrak{s}_p,\mathfrak{t}_p\in G_p$. Take $m\equiv1\pmod{2^a}$ and $m\equiv0\pmod{p^b}$. Then $\mathfrak{t}^m=\mathfrak{t}_2$, so $\rho(\mathfrak{t}_2)=T^m|_{\mathcal{V}}$ is diagonal with entries $\theta_Y^m$ for $Y\in\mathcal{R}$. These are $2^a$-th roots of unity, hence congruent to $1$ modulo $\mathfrak{P}$, so $\rho(\mathfrak{t}_2)\equiv I\pmod{\mathfrak{P}}$.

We claim that $\rho(\mathfrak{s}_2)=\rho(\mathfrak{t}_2)$. The identities
\[
\mathfrak{s}=\mathfrak{t}^{-1}(\mathfrak{s}\mathfrak{t}^{-1}\mathfrak{s}^{-1})\mathfrak{t}^{-1},\qquad(\mathfrak{s}\mathfrak{t})^3=\mathfrak{s}^2,\qquad\mathfrak{s}^4=1
\]
hold in $\operatorname{SL}_2(\mathbb{Z})$, as one checks with matrices, and hence for $\mathfrak{s}_2,\mathfrak{t}_2$ in its quotient $G_2$. Since $\rho(\mathfrak{t}_2)\equiv I$, the first identity gives $\rho(\mathfrak{s}_2)\equiv\rho(\mathfrak{s}_2)\rho(\mathfrak{s}_2)^{-1}=I\pmod{\mathfrak{P}}$. So $x:=\rho(\mathfrak{s}_2\mathfrak{t}_2)\equiv I\pmod{\mathfrak{P}}$, and $x^6=\rho(\mathfrak{s}_2^4)=I$ by the other two identities. The matrix $y=x^2$ satisfies $(y-I)(y^2+y+I)=y^3-I=0$, and $y^2+y+I\equiv3I\pmod{\mathfrak{P}}$ is invertible over $\Lambda$ because $3\notin\mathfrak{P}$. Hence $y=I$ and $x=x^3=\rho(\mathfrak{s}_2)^2$, that is, $\rho(\mathfrak{t}_2)=\rho(\mathfrak{s}_2)$.

Consequently $T^m|_{\mathcal{V}}=\rho(\mathfrak{s}_2)$ commutes with $\rho(\mathfrak{s}_2)\rho(\mathfrak{s}_p)=s|_{\mathcal{V}}$. By \eqref{eq:sV}, the $(W,Y)$-entries of the two products give $\theta_W^mS_{W,Y}=S_{W,Y}\theta_Y^m$, and $S_{W,Y}\neq0$ by \eqref{eq:W}. Thus $\theta_Y^m=\theta_W^m=1$ for $Y\in\mathcal{R}$, hence for all $Y\in J$ by \eqref{eq:zY}. Since also $\theta_Y^N=1$ and $\gcd(m,N)=p^b$, the order of $\theta_Y$ divides $p^b$.
\end{proof}

\section{The Gauss-sum bound and the proof}\label{sec:gauss}
We claim that
\begin{equation}\label{eq:gauss}
\sum_{Y\in\mathcal{R}}D_Y^2=p^2,\qquad \sum_{Y\in\mathcal{R}}D_Y^2\,\theta_Y^u=p\quad(p\nmid u).
\end{equation}
The $(\mathbf 1,z)$-entry of $S^2$, which is $4p^2$ times the charge conjugation matrix, gives $\sum_Y\lambda_YD_Y^2=0$, so $J$ carries half of $\sum_YD_Y^2=4p^2$ and $\mathcal{R}$ half of that. For $v$ prime to $N$, the higher Gauss sum $\tau_v(\mathcal{B}):=\sum_YD_Y^2\theta_Y^v$ equals $\dim(\mathcal{D})^2/\sigma(\dim(\mathcal{D}))=2p$ for a Galois automorphism $\sigma$ \cite[Theorem~4.4, (4.19)]{MR3997136}.
Since $v$ is odd, the contribution of each $z$-orbit outside $J$ cancels by \eqref{eq:zY}, and each orbit in $J$ contributes twice the term of its member in $\mathcal{R}$. Finally, choose $v$ odd with $v\equiv u\pmod{p^b}$ and use \cref{lem:twopart}.

Let $\Sigma_1$ and $\Sigma_p$ be the sums of $D_Y^2$ over the $Y\in\mathcal{R}$ whose twists have exact order $1$ and $p$, respectively. Averaging the second identity of \eqref{eq:gauss} over $u\in(\mathbb{Z}/p^b\mathbb{Z})^\times$ gives $p=\Sigma_1-\Sigma_p/(p-1)$, because the average of a primitive $p$-th root of unity over its unit powers is $-1/(p-1)$, and the average is zero at every exact order $p^j$ with $j\ge2$. Since $\Sigma_1+\Sigma_p\le p^2$, we have $\Sigma_1\le2p-1$.

Put $n_{A_E}=\dim_{\mathbb{C}}E$ and $n_Y=0$ for the other $Y\in\mathcal{R}$, so that $n_Y\ne0$ only if $\theta_Y=1$, by \eqref{eq:induced}. Semisimplicity of $\Gr(\mathcal{C})\otimes_{\mathbb{Z}}\mathbb{C}$ \cite[Corollary~3.7.7]{MR3242743} and the identity $\sum_E\dim_{\mathbb{C}}(E)/f_E=1$ \cite[Proposition~2.10]{MR3427429} give $\sum_{Y\in\mathcal{R}}n_Y^2=r$ and $\sum_{Y\in\mathcal{R}}n_YD_Y=p$. Consequently
\[
\sum_{\substack{Y\in\mathcal{R}\\ \theta_Y=1}}(D_Y-n_Y)^2=\Sigma_1-2p+r\le r-1.
\]
For each embedding of $K$ into $\mathbb{R}$, pick $\sigma$ extending it. The resulting objects $W_\sigma$ have distinct dimensions $\sigma(\varepsilon)$ and contribute $(\sigma(\varepsilon)-1)^2$ each. Keeping only these summands gives
\begin{equation}\label{eq:trace}
\mathrm{Tr}_{K/\mathbb{Q}}\big((\varepsilon-1)^2\big)\le r-1.
\end{equation}

\begin{proof}[Proof of the \mainthmref]
Suppose that $\mathcal{C}$ is not pointed, and put $d=[K:\mathbb{Q}]\ge2$. Since $V_K(\varepsilon)$ is the minimum over $c\in\mathbb{R}$ of $\sum_\sigma(\sigma(\varepsilon)-c)^2$, \cref{V_bound,eq:field,eq:variance,eq:rank,eq:trace} give
\[
\frac{p(d-1)}{d}\le V_K(\varepsilon)\le\mathrm{Tr}_{K/\mathbb{Q}}\big((\varepsilon-1)^2\big)\le r-1\le\frac{p+1}{2}.
\]
Hence $d\le2p/(p-1)<3$, so $d=2$. Write $\varepsilon=c_1\eta_1+c_2\eta_2$ in the Gauss period basis of $K$, and let $\varepsilon'$ be its other conjugate. Put $t=\mathrm{Tr}_{K/\mathbb{Q}}(\varepsilon)$ and $M=\varepsilon\varepsilon'\in\mathbb{Z}_{>0}$. By \eqref{eq:variance}, $(\varepsilon-\varepsilon')^2=2V_K(\varepsilon)=p(c_1-c_2)^2$. Thus
\[
(t-2)^2+p(c_1-c_2)^2=2\,\mathrm{Tr}_{K/\mathbb{Q}}\big((\varepsilon-1)^2\big)\le p+1.
\]
Since $c_1-c_2$ is a nonzero integer, its square is one and $(t-2)^2\le1$. In particular $0<t\le3$, and therefore $p=(\varepsilon-\varepsilon')^2=t^2-4M\le9-4=5$. Together with \eqref{eq:field}, this proves that $p=5$.

It remains to identify $\mathcal{C}$. Now $t=3$ and $M=1$, so $\varepsilon=(3-\sqrt5)/2$ and $\mathrm{FPdim}(\mathcal{C})=5\varphi^2$, where $\varphi=(1+\sqrt5)/2$. Moreover $\mathrm{Tr}_{K/\mathbb{Q}}((\varepsilon-1)^2)=3=(p+1)/2$, so $r=4$ by \eqref{eq:rank} and \eqref{eq:trace}. Let $K_F\supseteq K$ be the field generated by the $\mathrm{FPdim}(X)$. The characters $\kappa(\mathrm{FPdim})$ of $\Gr(\mathcal{C})$, for the embeddings $\kappa\colon K_F\hookrightarrow\mathbb{C}$, are distinct, and their formal codegrees $\kappa(\mathrm{FPdim}(\mathcal{C}))$ take each of the values $\mathrm{FPdim}(\mathcal{C})$ and $\mathrm{FPdim}(\mathcal{C})'=5/\varepsilon'$ exactly $[K_F:K]$ times. As $1/\mathrm{FPdim}(\mathcal{C})+1/\mathrm{FPdim}(\mathcal{C})'=(\varepsilon+\varepsilon')/5=3/5$ and all formal codegrees are positive by \eqref{eq:induced}, the identity $\sum_E\dim_{\mathbb{C}}(E)/f_E=1$ forces $K_F=K=\mathbb{Q}(\sqrt5)$. From $r=4$, $\mathrm{FPdim}(\mathcal{C})=5\varphi^2$ and $K_F=\mathbb{Q}(\sqrt5)$, the computation of $\Gr(\mathcal{C})$ in \cite[Example~5.1.2(v)]{MR3943751}, which involves only Frobenius--Perron dimensions, shows that the simple objects of $\mathcal{C}$ are $\mathbf 1,X,Y,Z$ with $X\otimes X\cong\mathbf 1\oplus X$, $Y\otimes Y\cong\mathbf 1\oplus Y$, and $X\otimes Y\cong Y\otimes X\cong Z$.

We show that $\mathcal{D}$ contains a fusion subcategory on which $\pi$ restricts to an equivalence, so that $\mathcal{C}$ admits a spherical structure \cite[Section~5.1]{MR3427429}; then $\mathcal{C}\simeq\mathrm{Fib}\boxtimes\mathrm{Fib}^\sigma$ by \cite[Example~5.1.2(v)]{MR3943751}, where this category is denoted $\mathrm{YL}\boxtimes\overline{\mathrm{YL}}$. Lifts of self-dual objects are self-dual \cite[Section~5.1(a)]{MR3427429}, so a lift $X'$ of $X$ satisfies $X'\otimes X'\cong\mathbf 1\oplus X''$ for a lift $X''$ of $X$. Since $\delta=F(z)$ commutes with every object and $\delta\otimes\delta\cong\mathbf 1$, one of $X'$ and $\delta\otimes X'$ is a lift $X^+$ with $X^+\otimes X^+\cong\mathbf 1\oplus X^+$. Choose $Y^+$ in the same way. Then $X^+\otimes Y^+$ and $Y^+\otimes X^+$ are lifts of $Z$ of the same nonzero dimension, so both are isomorphic to one lift $Z^+$. Consequently every tensor product of copies of $X^+$ and $Y^+$ is a direct sum of copies of the self-dual objects $\mathbf 1,X^+,Y^+,Z^+$. These span a fusion subcategory of $\mathcal{D}$, and $\pi$ restricts to an equivalence from it onto $\mathcal{C}$, because it maps their isomorphism classes bijectively onto those of simple objects of $\mathcal{C}$.
\end{proof}

\section{Conjectures and future directions}\label{sec:conjectures}

Classification schema organized by prime factorizations have an obvious trajectory, i.e.\ including more and more primes \emph{ad nauseum}.  Here we present some conjectures and future directions which are either less obvious, or explicitly identify a target for future reasearchers.

\begin{conjecture}
    Let $p$ be a prime, $m$ a positive square-free integer coprime to $p$, and $\mathcal{C}$ a spherical fusion category whose global dimension $D$ has norm $p^2m$.  Then either $D=p^2m$ or $\mathcal{C}$ is Galois conjugate to a pseudounitary fusion category, and one of the following is true:
\begin{enumerate}
        \item $m=p+4$ and $\mathcal{C}$ is a $\mathbb{Z}/p\mathbb{Z}+p$ near-group fusion category,
        \item $m=p^2+4$ and $\mathcal{C}$ is a $\mathbb{Z}/p\mathbb{Z}$ Haagerup-Izumi fusion category, or $\mathcal{C}$ is  equivalent to the  commutative Motita dual of $\mathbb{Z}/p\mathbb{Z}$ Haagerup-Izumi fusion category,
        \item $m=5$ and $\mathcal{C}$ is Galois conjugate to $\mathrm{Vec}_{\mathbb{Z}/p\mathbb{Z}}^\omega\boxtimes\mathrm{Fib}$ for some $\omega\in H^3(\mathbb{Z}/p\mathbb{Z},\mathbb{C}^\times)$,
        \item $p=5$, $m=1$, and $\mathcal{C}$ is a Galois conjugate of $\mathrm{Fib}^{\boxtimes2}$,
        \item $p=7$, $m=1$, and $\mathcal{C}$ is a Galois conjugate of $\mathcal{C}(\mathfrak{sl}_2,5)_\mathrm{ad}$.
    \end{enumerate}
    \label{con:1}
\end{conjecture}

\begin{question}
    If Conjecture \ref{con:1} is true, does there exist a nonspherical fusion category with irrational global dimension that is not contained on the list in Conjecture \ref{con:1}?
\end{question}
Let $\mathcal{C}$ be a spherical fusion category with formal codegree $f$ and norm $N(f)$.  In \cite{MR4167661}, the second author proved that the $p$-adic valuation of $N(f)$ is at least $\frac{1}{2}[\mathbb{Q}(f):\mathbb{Q}]$ for some prime $p$.  This is unsatisfying since there is no control over which prime satisfies this condition.  We conjecture that formal codegrees are always at least ``half-divisible'' by their prime divisors.

\begin{conjecture}
    Let $\mathcal{C}$ be a fusion category with formal codegree $f$ and norm $N(f)$.  For any $p$ dividing $N(f)$, the $p$-adic valuation of $N(f)$ is at least $\frac{1}{2}[\mathbb{Q}(f):\mathbb{Q}]$.
\end{conjecture}
For example, let $\mathcal{EH}$ be one of the fusion categories associated with the extended Haagerup subfactor.  Then $N(\dim(\mathcal{EH}))=21125=5^3\cdot13^2$ while $\frac{1}{2}[\mathbb{Q}(\dim(\mathcal{EH})):\mathbb{Q}]=\frac{3}{2}$.  For a nonpivotal example, let $\mathcal{NP}$ be one of the initial nonpivotal examples found in \cite{hanlin2026fusioncategoriespivotalstructures}.  Then $N(\dim(\mathcal{NP}))=2^{60}\cdot3^4$ while $\frac{1}{2}[\mathbb{Q}(\dim(\mathcal{NP})):\mathbb{Q}]=4$.

Throughout the following three conjectures, let $p$ be a prime
and $\mathcal C$ a  fusion category
with global dimension $D$. Write
$d:=[\mathbb Q(D):\mathbb Q]$ and
$N(D)=p^a$,
where $a$ is a positive integer.
For odd $n\ge 5$, set $\mathcal{T}_n=\mathcal{C}(\mathfrak{sl}_2,n-2)_{\mathrm{ad}}$;
for $p\ge 5$, set $\mathcal{B}_p=\mathcal{C}(\mathfrak{sl}_2,2p-2)^0_{\mathbf{1}\oplus V_{2p-2}}$,
the category of local modules over the commutative \'etale algebra
$\mathbf{1}\oplus V_{2p-2}$.
For $\Phi\in\{A_2,B_2,G_2\}$,
let $\mathcal R_\Phi(p)$ denote the full fusion subcategory
of the semisimplified tilting category of type $\Phi$ at
$q=e^{\pi i/p}$ consisting of objects whose simple constituents
have highest weights in the root lattice, with short roots
normalized to have squared length $2$.

\begin{conjecture}[$a\le d$]
    Let $p$ be a prime and $\mathcal{C}$ a fusion
    category whose global dimension $D$ has degree $d$ and
    norm $p^a$, where $0<a\le d$. Then either $D=p$ or, up to tensor equivalence, one of the following holds:
    \begin{enumerate}
        \item $p=2d+1$, $a=d-1$, and $\mathcal{C}$ is a Galois conjugate of $\mathcal{T}_p$,
        \item $p=2d+1$, $a=d$, and $\mathcal{C}$ is a Galois conjugate of $\mathcal{B}_p$.
    \end{enumerate}
    \label{conj:global-a-le-d}
\end{conjecture}

\begin{conjecture}[$a=d+1$]
    Let $p$ be a prime and $\mathcal{C}$ a fusion
    category whose global dimension $D$ has degree $d$ and
    norm $p^{d+1}$. Then either $D=p^2$ or, up to tensor equivalence, one of the following holds:
    \begin{enumerate}
        \item $p=5$, $d=2$, and $\mathcal{C}$ is a Galois
      conjugate of $\mathrm{Fib}^{\boxtimes 3}$,
      $\mathrm{Fib}^{\boxtimes 2}\boxtimes\mathrm{Fib}^\sigma$, or
      $\mathrm{Vec}_{\mathbb{Z}/5\mathbb{Z}}^\omega\boxtimes\mathrm{Fib}$
      for some $\omega\in H^3(\mathbb{Z}/5\mathbb{Z},\mathbb{C}^\times)$,
        \item $p=7$, $d=3$, and $\mathcal{C}$ is a Galois conjugate of
        $\mathcal{T}_7\boxtimes\mathcal{T}_7^\tau$
        for some $\tau\in\operatorname{Gal}
        (\overline{\mathbb{Q}}/\mathbb{Q})$,
        \item $p=11$, $d=5$, and $\mathcal{C}$ is a Galois conjugate of
        $\mathcal{R}_{B_2}(11)$.
    \end{enumerate}
    \label{conj:global-d-plus-one}
\end{conjecture}

\begin{conjecture}[$a=d+2$]
    Let $p$ be a prime and $\mathcal{C}$ a  fusion
    category whose global dimension $D$ has degree $d$ and
    norm $p^{d+2}$. Then either $D=p^3$ or, up to tensor equivalence, one of the following holds:
    \begin{enumerate}
        \item $p=3$, $d=3$, and $\mathcal{C}$ is a Galois conjugate of $\mathcal{T}_9$,
        \item $p=5$, $d=2$, and $\mathcal{C}$ is a Galois
      conjugate of $\mathrm{Fib}^{\boxtimes 4}$,
      $\mathrm{Fib}^{\boxtimes 3}\boxtimes\mathrm{Fib}^\sigma$, or
      $\mathrm{Vec}_{\mathbb{Z}/5\mathbb{Z}}^\omega\boxtimes\mathcal{B}_5$
      for some $\omega\in H^3(\mathbb{Z}/5\mathbb{Z},\mathbb{C}^\times)$,
       \item $p=7$, $d=3$, and $\mathcal{C}$ is a Galois
      conjugate of either
      $\mathrm{Vec}_{\mathbb{Z}/7\mathbb{Z}}^\omega\boxtimes\mathcal{T}_7$
      for some $\omega\in H^3(\mathbb{Z}/7\mathbb{Z},\mathbb{C}^\times)$,
      or $\mathcal{T}_7\boxtimes\mathcal{B}_7^\tau$ for some
      $\tau\in\operatorname{Gal}(\overline{\mathbb{Q}}/\mathbb{Q})$,
        \item $p=11$, $d=5$, and $\mathcal{C}$ is a Galois conjugate of
        $\mathcal{R}_{A_2}(11)$,
        \item $p=13$, $d=3$, and $\mathcal{C}$ is a Galois conjugate of $\mathcal{T}_{13}\boxtimes\mathcal{T}_{13}^{\tau}$ for some $\tau\in\operatorname{Gal}(\overline{\mathbb{Q}}/\mathbb{Q})$,
        \item $p=13$, $d=6$, and $\mathcal{C}$ is a Galois conjugate of
        $\mathcal{R}_{B_2}(13)$,
        \item $p=17$, $d=8$, and $\mathcal{C}$ is a Galois conjugate of
        $\mathcal{R}_{G_2}(17)$.
    \end{enumerate}
    \label{conj:global-d-plus-two}
\end{conjecture}
As $p$ ranges over the primes greater than $3$, the categories
$\mathcal{B}_p$ provide infinitely many pairwise tensor
inequivalent examples with $a=d$.
On the other hand, Conjectures~\ref{conj:global-d-plus-one}
and~\ref{conj:global-d-plus-two} predict that only finitely
many fusion categories with $d\ge2$ occur when
$a-d=1$ or $2$, up to tensor equivalence.

The second author proved in \cite[Theorem~3.1]{MR4167661} that there are
only finitely many fusion categories, up to tensor equivalence,
whose global dimensions have a prescribed norm.
It is natural to ask whether a similar finiteness result
holds when only the difference $a-d$ is fixed.
\begin{question}
    \label{quest:finiteness-a-minus-d}
    For each fixed integer $k\ge1$, are there only finitely
    many tensor equivalence classes of fusion categories
    $\mathcal{C}$ whose global dimension $D$ has degree
    $d\ge2$ and satisfies $N(D)=p^{d+k}$ for some prime $p$?
\end{question}


\begin{flushleft}\small\medskip
Yue Meng\\*
School of Mathematics, Yangzhou University, Yangzhou 225002, China\\*
\texttt{DX120250050@stu.yzu.edu.cn}

\medskip
Andrew Schopieray\\*
Mathematics Department, SUNY Plattsburgh, Plattsburgh, NY 12901, USA\\*
\texttt{ascho013@plattsburgh.edu}

\medskip
Zhiqiang Yu\\*
School of Mathematics, Yangzhou University, Yangzhou 225002, China\\*
\texttt{zhiqyumath@yzu.edu.cn}
\end{flushleft}
\end{document}